\documentclass[12pt]{amsart}
\usepackage{amsmath,amssymb,amsfonts,amsthm,amsopn}
\usepackage{latexsym,graphicx}
\usepackage{xcolor}
\usepackage{color, colortbl}
\usepackage{pb-diagram}
\usepackage[title]{appendix}
\usepackage{tikz-cd}
\usepackage{tikz}
\usepackage{enumerate,hyperref}  
\usepackage{mathtools}

\mathtoolsset{showonlyrefs}

\usepackage{multirow}

\newcommand{\tf}{time-frequency}

\newcommand{\tfs}{time-frequency shift}

\newtheorem{theorem}{Theorem}[section]
\newtheorem{lemma}[theorem]{Lemma}
\newtheorem{corollary}[theorem]{Corollary}
\newtheorem{proposition}[theorem]{Proposition}
\newtheorem{definition}[theorem]{Definition}

\newtheorem{remark}[theorem]{Remark}
\theoremstyle{definition}
\newtheorem{example}[theorem]{Example}

\newcommand{\beqa}{\begin{eqnarray*}}
\newcommand{\eeqa}{\end{eqnarray*}}

\newcommand{\field}[1]{\mathbb{#1}}
\newcommand{\bR}{\field{R}}        
\newcommand{\bN}{\field{N}}        
\newcommand{\bC}{\field{C}}        
\def\al{\alpha}                    
\def\be{\beta}

\def\la{\lambda}

\def\eps{\epsilon}

\def\cF{\mathcal{F}}              
\def\cS{\mathcal{S}}

\def\cH{\mathcal{H}}
\def\cB{\mathcal{B}}

\def\cU{\mathcal{U}}

\def\cT{\mathcal{T}}

\def\a{\aleph}

\def\rd{\bR^d}

\def\rdd{{\bR^{2d}}}

\def\lrd{L^2(\rd)}
\def\lrdd{L^2(\rdd)}

\def\l{\langle}

\def\<{\left<}
\def\>{\right>}

\def\mv1{M_v^1}

\def\mn{(m,n)}
\def\mn'{(m',n')}

\def\a{\alpha}
\def\b{\beta}
\def\z{\zeta}

\def\i{\infty}

\def\Ren{\mathbb{R}^d}

\def\sch{\mathcal{S}}

\def\Sn2{S_{2}(L^{2}(\Ren))}
\def\S1{S_{1}(L^{2}(\Ren))}
\def\sig00{\sigma_{0,0}}

\def\la{\langle}
\def\ra{\rangle}

\begin{document}

\begin{abstract}
We introduce the class of Gelfand-Shilov operators that plays the same role as the class of test functions of Gelfand-Shilov plays in harmonic analysis, and  the $\eps-$ Gelfand-Shilov classes. In the case of functions, there is a characterization of these classes of functions in terms of the short-time Fourier transform. We derive analogous results for the polarized Cohen's class of operators, which rely on expressing the latter in terms of the phase space short-time Fourier transform of their respective Weyl symbols. Finally, we prove a characterization of the Gelfand-Shilov classes of operators in terms of Garg-Thangavelu's Hermite operators.     
\end{abstract}

\title[Gelfand-Shilov operators and QTFA]{Gelfand-Shilov operators and quantum time-frequency analysis}

\author{Franz Luef}
\address{Department of Mathematical Sciences, NTNU Trondheim, Alfred Getz vei 1, 7034
Trondheim, Norway}
\email{franz.luef@ntnu.no}

\author{Edoardo Pucci}
\address{Universit\`a di Torino, Dipartimento di Matematica, via Carlo Alberto 10, 10123 Torino, Italy}
\email{edoardo.pucci@unito.it}

\thanks{}
\subjclass[2020]{}
\maketitle

\section{Introduction}

During the past years, problems in mathematical physics, noncommutative geometry and quantum harmonic analysis have led to the introduction of function spaces over quantum tori and quantum Euclidean spaces, which are analogs of Besov spaces, Sobolev spaces, modulation spaces, Schwartz spaces and tempered distributions. In \cite{KKW} Schwartz operators and tempered operators have been used as operator analogs of Schwartz functions and tempered distributions. We continue this line of research and extend this list of operator variants of function spaces by the class of Gelfand-Shilov operators. 

The theory of classical \textit{Gelfand-Shilov} spaces has been introduced by I.M. Gelfand and G.E. Shilov in a series of papers \cite{GS,GS1,GS2}.  Here, we define the \textbf{Gelfand-Shilov} space $\cS^s_r(\rd)$,  given $s,r\geq 0$, in terms of the \textit{position} and \textit{momentum} operators:
\begin{equation}\label{posmomops}
     (Q_i\varphi)(x)=x_i\varphi(x),\quad  (P_i\varphi)(x):=\frac{1}{2\pi i}\partial_{x_i}\varphi(x).
\end{equation}

Namely, as the set of all Schwartz functions $f\in\cS(\rd)$ for which $\exists h>0$ such that:\begin{equation}\label{Gevrey1}
    \|Q^{\al}P^{\b}f\|_2\lesssim h^{|\al|+|\b|}(\al!)^r(\b!)^s,\quad \al,\b\in\bN^d,
\end{equation}
 where $Q^{\alpha}:=Q_1^{\alpha_1}\dots Q_d^{\alpha_d},\ P^{\beta}:=P_1^{\beta_1}\dots P_d^{\beta_d}.$ We underline that the constant $h>0$ is independent of $\al$ and $\b$. Their relevance in time-frequency analysis stems from the quantitative information they provide on the decay of functions and their Fourier transforms. Equivalently (c.f. \cite{teof1,teof2}), $f\in\cS(\rd)$ belongs to $\cS^s_r(\rd)$ ($s,r>0)$ if and only if there exist $h,k>0$ such that 
 \begin{equation}\label{GSdecaychar}
     |f(x)|\lesssim e^{-h|x|^{1/r}},\quad  |\hat f(\xi)|\lesssim e^{-k|\xi|^{1/s}},\quad x,\xi\in\rd.
 \end{equation}
These spaces can be considered as spaces where the \textit{time-frequency} information on the signal $f$ is refined. However, it is not so refined as to preclude a characterization by using time-frequency representations such as the \textit{short-time Fourier transform} (STFT). For $f,g\in L^2(\rd)$, the STFT of $f$ with respect to the window $g$ is defined by\begin{equation}\label{stft}
    V_gf(x,\xi):=\int_{\rd}f(t)\overline{g(t-x)e^{-2\pi i t\cdot \xi}}dt=\la f,\pi(x,\xi)g\ra,\quad x,\xi\in\rd,
\end{equation}
where $\pi(x,\xi)f(t):=e^{2\pi i t\cdot \xi}f(t-x)$. 

Gr\"ochenig and Zimmermann showed in \cite{grozimm} that if $g\in\cS^s_r(\rd)\setminus \{0\}$, then $f\in\cS^s_r(\rd)$ if and only if there exist $h,k>0$ such that:\begin{equation*}
    |V_gf(x,\xi)|\lesssim e^{-h(|x|^{1/r}+|\xi|^{1/s})},\quad |\widehat{V_gf}(y,\eta)|\lesssim e^{-k(|y|^{1/s}+|\eta|^{1/r})},\quad x,\xi,y,\eta\in\rd.
\end{equation*}

Since the STFT is a tool to offer a simultaneous description of the signal $f$ both in time and frequency, it is affected by an intrinsic error due to the uncertainty principles \cite{FollandSitaram}. For the reasons mentioned above, this error is not visible through the lens of Gelfand-Shilov spaces, instead, it is necessary to choose a setting where the time-frequency information on the signal is even more precise. Focusing on the case $s=r$, subclasses of $\cS^s_s(\rd)$ were defined in \cite{CGPT} by fixing the coefficient in the exponential characterization \eqref{GSdecaychar}.

\begin{definition}\label{defepsgs}
    Let $s\geq 1/2$, $\eps>0$. The $\eps-$Gelfand-Shilov class $\cS^{s,\eps}_s(\rd)$ is the set of functions $f\in\cS(\rd)$ such that \begin{equation}\label{epsgs}
        |f(x)|\lesssim e^{-\eps|x|^{1/s}},\quad  |\hat f(\xi)|\lesssim e^{-\eps|\xi|^{1/s}},\quad x,\xi\in\rd.
    \end{equation}
\end{definition}
A particular case of these spaces, for $s=1/2$ and in dimension $d=1$, was also studied by Vemuri in \cite{Vemuri}, while similar spaces of functions have been investigated recently in connection with the exponential decay of the Hermite coefficients in \cite{NTV,Toft1}. Naturally, working in $\cS^{s,\eps}_s(\rd)$ with bigger $\eps>0$ means working with more phase-space-concentrated signals. The action of the STFT on the $\eps-$ Gelfand-Shilov classes produces a loss in information about the phase-space concentration of the signal. However, a quantitative, refined result about the decay rate of the STFT was obtained in \cite{CGPT} 
\begin{theorem}\label{thm12CGPT}{(\cite{CGPT}, Theorem 1.2.)}
     Let $f, g \in \cS^{s,\eps}_s(\rd)$ with $s \ge \frac{1}{2}$ and $\eps>0$. Then $V_g f$ belongs to $\cS^{s,\delta}_s(\rdd),$  for every $\delta>0$ satisfying
\begin{equation}\label{delta-stft}
\begin{cases}
    \delta=\eps/4, & s=1/2 \\
    \delta <    2^{1-\frac{3}{2s}} \, \eps, & 1/2 < s < 1\\
    \delta < 2^{-\frac{1}{2s}}\, \eps, & s \ge 1. 
\end{cases}
\end{equation}
\end{theorem}

This constituted the main ingredient in \cite{CGPT} for studying the \textit{Gabor matrix} decay of particular Schr\"odinger propagators. More generally, for a linear operator $T$ on $L^2(\rd)$ we define its Gabor matrix as the function:  \begin{equation}\label{GMofT}
   G_T(w,z):=\la T(\pi(z)g),\pi(w)\gamma\ra,\quad w,z\in\rdd.
\end{equation}
Several works in the literature have established that ``rapid" off-diagonal decay of the $G_T$ might imply boundedness properties for $T$ on families of function spaces. In this direction, see \cite{CN} or \cite{CNT,TRAP} for a more in-depth treatment of semigroups generated by quadratic differential operators, including Schr\"odinger propagators. \ \\ \ \\ 
The aim of this paper is to develop a framework that allows the study of problems analogous to those mentioned above in the context of \textit{Quantum time-frequency analysis}. There, the role of functions on $L^2(\rd)$ is played by Hilbert-Schmidt operators ($\cH\cS)$ and usual linear operators on $L^2(\rd)$ are substituted by operator-valued maps such as \textit{quantum channels} (c.f. \cite{schupp}). To be more precise, the extension of typical harmonic analysis tools, including convolutions and Fourier transforms, to operators was due to Werner, who developed Quantum Harmonic Analysis (QHA) in 1984 \cite{Werner}. In that context, the translation of an operator $S$ was introduced as \begin{equation}\label{optransl}
    \alpha_z(S):=\pi(z)S\pi(z)^*.
\end{equation}

Quantum time-frequency analysis was recently formulated in \cite{LuefMcN} to expand the approach of QHA by defining a projective representation of double-phase space $\bR^{4d}\ni(w,z)\mapsto \gamma_{w,z}$, where\begin{equation}\label{gammawz}
    \gamma_{w,z}(S):=\pi(z)S\pi(w)^*,\quad S\in\cH\cS,
\end{equation}
 which express the quantum counterpart of the  Schr\"odinger representation $\pi(x,\xi)$. Consequently, as matrix coefficients associated to $\pi(x,\xi)$ led to the definition of the STFT, matrix coefficients associated to $\gamma_{w,z}$  lead to the definition of the \textit{Polarized Cohen's class}: \begin{equation}\label{PCC}
    Q_ST(w,z):=\la T,\gamma_{w,z}(S)\ra_{\cH\cS},\quad T,S\in\cH\cS.
\end{equation}

From this perspective, motivated by the importance of understanding the decay of the STFT in the classical framework, our goal is to prove decay results for the Polarized Cohen's class like in Theorem \ref{thm12CGPT}. Inspired by the definition of Schwartz operators in \cite{KKW}, we introduce the notion of \textit{Gelfand-Shilov classes of operators} $\cS^s_r(L^2)$, which are spaces of operators $T\in\cH\cS$ for which the composition $Q^{\a}P^{\b}TP^{\b'}Q^{\a'}$ is well defined and its operator norm satisfies a condition of the type \eqref{Gevrey1} for some constant $h>0$ (see Section 4 for a rigorous discussion). Next, we focus on the symmetric case $s=r$ and, by fixing the constant $h$ we can identify subclasses $\cS^s_{s;h}(L^2)$ of Gelfand-Shilov operators where explicit decay estimates on the Weyl symbols could be derived:
\begin{theorem}\label{Weyldecayprop}
     Let $s\geq 1/2$, $h>0$ and $S\in\cS^s_{s;h}(L^2)$, then its Weyl symbol $\sigma_S$ satisfies:\begin{equation}\label{Weyldecay1}
        |\sigma_S(z)|\lesssim e^{-\zeta|z|^{1/s}},\quad |\widehat {\sigma_S}(\eta)|\lesssim e^{-\zeta|\eta|^{1/s}}, \quad z,\eta\in\rdd,
    \end{equation}
    for every $\zeta<\overline{\zeta}=\overline{\zeta}(s,d,h)$, where \begin{equation}\label{zetasigned}
        \overline{\zeta}(s,d,h)= \begin{cases}
         2^{1-2/s}s(2dh2^{\max\{1,s\}})^{-1/s}\  &s\in (2/3,1)\\
         \frac{s}{4}(2dh2^{\max\{1,s\}})^{-1/s}\ &otherwise
    \end{cases}
    \end{equation} Or, in other words,\begin{equation}\label{Weyldecay2}
        \sigma_S\in \bigcap_{\z<\overline{\z}}\cS^{s,\z}_s(\rdd).
        \end{equation}
\end{theorem}

Finally, $\cS^s_{s;h}(L^2)$ provides the right setting to obtain the desired quantitative decay result for the Polarized Cohen's class:

\begin{theorem}\label{thmdecayQST}
     Let $s\geq 1/2$, $h>0$ and $S,T\in\cS^s_{s;h}(L^2)$, then $Q_ST$ satisfies the decay estimate:\begin{equation} \label{decayQST}
            |Q_ST(w,z)|\lesssim e^{-\delta|(w,z)|^{1/s}},\quad (w,z)\in\bR^{4d},
            \end{equation}

            for all $\delta <2^{-1/2s}\overline{\delta}$, where \begin{equation}\label{deltasigned}
                \overline{\delta}=\begin{cases}
                    \overline{\z}/4,\quad &s=1/2,\\
                    2^{1-3/2s}\overline{\z},\quad &1/2<s<1,\\
                    2^{-1/2s}\overline{\z},\quad & s\geq 1.
                     \end{cases}
                \end{equation}
            and $\overline{\z}=\overline{\z}(s,d,h)$ is given by equation \eqref{zetasigned}.
\end{theorem}

\section {Preliminaries}
\subsection{Time-frequency analysis and functional analysis tools}
We denote by 
$xy=x\cdot y$ the scalar product on $\Ren$.  The space   $\sch(\Ren)$ is the Schwartz class whereas its dual $\sch'(\Ren)$ is the space of tempered distributions. The brackets  $\la f,g\ra$ are the extension to $\sch' (\Ren)\times\sch (\Ren)$ of the inner product $\la f,g\ra=\int f(t){\overline {g(t)}}dt$ on $L^2(\Ren)$ (conjugate-linear in the second component). A point in the phase space (or \tf\ space) is written as
$z=(x,\xi)\in\rdd$, and  the corresponding phase-space shift (\tfs )
acts as
$
\pi (z)f(t) = e^{2\pi i \xi t} f(t-x),\ t\in\rd
$, that is the composition of the translation and modulation operators \begin{equation*}
    T_xf(t):=f(t-x),\quad M_{\xi}f(t):=e^{2\pi i t\xi} f(t),\quad t,x,\xi\in\rd.
\end{equation*}

The notation $f\lesssim g$ means that there exists $C>0$ such that $ f(x)\leq Cg(x)$  for every $x$. The symbol $\lesssim_t$ is used to stress that $C=C(t)$. If $ g\lesssim f\lesssim g$ (equivalently, $ f \lesssim g\lesssim f$), we write $f\asymp g$. Given two measurable functions $f,g:\rd\to\bC$, we set $f\otimes g(x,y):=f(x)g(y)$. We use the following convention for the Fourier transform: For $f\in L^1(\rd)$ we define 
\begin{equation*}
    \hat f(\xi)=\int_{\rd}f(t)e^{-2\pi i t\xi}dt,\quad \xi\in\rd.
\end{equation*}
If $f,g\in L^2(\rd)$, the \textbf{short-time Fourier transform} of $f$ with respect to the window $g$ is defined in \eqref{stft}, while the (cross-)\textbf{Wigner distribution} is given by\begin{equation}\label{wigner}
    W(f,g)(z)
:=
\int_{\mathbb{R}^d}
f\left(x+\frac{t}{2}\right)
\overline{g\left(x-\frac{t}{2}\right)}
e^{-2\pi i\omega t}\,dt.
\end{equation}

The trace of a positive bounded operator $S \in \cB(L^2(\rd))$ as
\[
\operatorname{tr}(S) := \sum_n \la Se_n,e_n\ra,
\]
where $\{e_n\}_{n\in\mathbb{N}}$ is an orthonormal basis for $L^2(\mathbb{R}^d)$and the trace does not depend on the choice of basis.

The trace class of operators corresponds to those bounded operators with finite trace of their positive part;
\[
\mathcal{S}^1 := \{S \in \cB(L^2(\mathbb{R}^d)) : \operatorname{tr}((S^*S)^{1/2}) < \infty\},
\]
and is a Banach space and ideal of the bounded operators. The Hilbert--Schmidt operators are defined as the operators
\[
\cH\cS := \{T \in \cB(L^2(\mathbb{R}^d)) : T^*T \in \mathcal{S}^1\}.
\]

The Hilbert--Schmidt operators form a Hilbert space equipped with the inner product
\[
\la S,T\ra_{\cH\cS} = \operatorname{tr}(ST^*)
\]
and contains $\mathcal{S}^1$ as a dense proper ideal. Since trace class and Hilbert--Schmidt operators are compact, they admit a spectral decomposition
\[
S = \sum_{n\in\mathbb{N}} \lambda_n \psi_n \otimes \phi_n,
\]
where $\lambda_n$ are the singular values of $S$, $\{\psi_n\}_{n\in\mathbb{N}}$ and $\{\phi_n\}_{n\in\mathbb{N}}$ are orthonormal sets and the sum converges in operator norm. The rank one operator here is defined as
\[
\psi \otimes \phi := \la \cdot,\phi\ra\psi.
\]

 The integral of an operator $S \in \cB(L^2(\mathbb{R}^d))$ is defined as the tempered distribution $K_S$ such that
\[
\la Sf,g\ra_{\mathcal{S}',\mathcal{S}}
=
\la K_S,g\otimes \overline{f}\ra_{\mathcal{S}',\mathcal{S}}.
\]

For a Hilbert--Schmidt operator $S$, the kernel
$
K_S \in L^2(\mathbb{R}^{2d}),
$
and conversely any kernel
$
K_S \in L^2(\mathbb{R}^{2d})
$
defines a Hilbert--Schmidt operator \cite{Pool}. Alternatively, one can consider the Weyl symbol of an operator, $\sigma_S$. In the context of quantum time-frequency analysis, the Weyl symbol is best understood as the extension of the Wigner distribution in the rank one case to general operators.

The Weyl symbol of the rank one operator $f\otimes g$ is then given by
\[
\sigma_{f\otimes g}=W(f,g),
\]
and extended linearly to the Hilbert--Schmidt operators. By an application of Moyal’s identity for the Wigner distribution, we find that
\[
\langle L_\sigma f,g\rangle_{L^2}
=
\langle \sigma,W(g,f)\rangle_{L^2},
\]
where $L_\sigma$ is the unique Hilbert--Schmidt operator with symbol $\sigma$. The Weyl quantization $\sigma \mapsto L_\sigma$
is unitary from  $L^2(\mathbb{R}^{2d})$
to $\cH\cS$, and by considering Schwartz functions, extended by duality to tempered distributions. The connection between the integral kernel of $S\in\cB(L^2(\rd))$ and its Weyl symbol is expressed by the equation

\begin{equation}\label{kerneltoweyl}
\sigma_S = \mathcal{F}_2\cT K_S,
\end{equation}
where $\cT F(x,y)=F(x+\frac{y}{2},x-\frac{y}{2})$ and $\cF_2$ denotes the partial Fourier transform with respect to the second variable. Here the symplectic Fourier transform
\begin{equation*}
\mathcal{F}_\Omega f(z)
:=
\int_{\mathbb{R}^{2d}}
f(z')
e^{-2\pi i(x'\omega-x\omega')}\,dz'
\end{equation*}
is the appropriate notion of a Fourier transform on phase space.

\subsection{The Schwartz class of operators}
We provide here a concise treatment of the Schwartz class of operators and we refer the reader to \cite{KKW} for a more detailed exposition.

Given a multi-index $\a=(\a_1,\dots,\a_d)\in\bN^d$, its length is the scalar $|\a|=\a_1+\cdots+\a_d.$ If $\a\in\bN^d$ and $\b\in\bN^k$, then we define:\begin{equation*}
    \a\vee \b:=(\a_1,\dots,\a_d,\b_1,\dots,\b_k)\in\bN^{d+k}.
\end{equation*}

The domain of arbitrary powers of position and momentum operators (defined in \eqref{posmomops}) are dense subspaces of $L^2(\rd)$ given by:\begin{equation*}
    D(Q^{\alpha})=\{\varphi\in \lrd\:\ Q^{\alpha}\varphi\in\lrd\}\supset C_c^{\i}(\rd),
\end{equation*}
and 
\begin{equation*}
    D(P^{\beta})=\{\varphi\in \lrd\:\ P^{\beta}\varphi\in\lrd\}\supset C_c^{\i}(\rd).
\end{equation*}\ \\ 
By writing $P^{\beta}\varphi\in\lrd$ we mean that the weak derivative $\partial^{\beta}\varphi$ exists and it is in $\lrd$.
$Q^{\alpha}$ and $P^{\beta}$ are densely defined linear operators from their domains to $\lrd$ and they are self-adjoint.
Our convention for the Fourier transform requires the constant $\frac{1}{2\pi i }$ in the momentum operator  to ensure that:\begin{equation*}
    \la P_if,f\ra=\int_{\rd}\xi_i|\hat f(\xi)|^2d\xi,\quad \forall f\in D(P_i).
\end{equation*}
The Schwartz class of functions on $\rd$ can be characterized as:
\begin{equation*}
    \cS(\rd)=\{f\in C^{\i}(\rd)\ :\ p_{\alpha\beta}(f):=\|Q^{\alpha}P^{\beta}f\|_2<\i,\ \forall \alpha,\beta\in\bN^d\}
\end{equation*}
$\cS(\rd)$ is a Fréchet space with the topology induced by the countable and separate family of Schwartz seminorms $\{p_{\alpha\beta}\}$. 

\begin{definition}
    A bounded linear operator $T\in\cB(L^2)$ is said to be a \textbf{Schwartz operator} if the sesquilinear form:\begin{equation}\label{sesq}
        \cS(\rd)\times\cS(\rd)\ni (\psi,\varphi)\longmapsto \la TP^{\beta'}Q^{\alpha'}\psi,P^{\beta}Q^{\alpha}\varphi\ra\in\bC
    \end{equation}
    is bounded with respect to the Hilbert norm $\forall \alpha,\alpha',\beta,\beta'\in\bN^d$, that is,\begin{equation}\label{OpSchwartzsemin}
        \| T\|_{\alpha,\alpha',\beta,\beta'}:=\sup\{|\la TP^{\beta'}Q^{\alpha'}\psi,P^{\beta}Q^{\alpha}\varphi\ra|\:\ \psi,\varphi\in\cS(\rd),\ \|\psi\|_2=\|\varphi\|_2=1\}<\i,
    \end{equation}
    $\forall \alpha,\alpha',\beta,\beta'\in\bN^d$.
    We denote the set of Schwartz operators by $\cS(L^2)$.
\end{definition}

\begin{remark}
    If $T\in\cS(L^2)$, then $\exists!\ T_{\alpha,\alpha',\beta,\beta'}\in\cB(L^2)$ $s.t.$ \begin{equation*}
        \la TP^{\beta'}Q^{\alpha'}\psi,P^{\beta}Q^{\alpha}\varphi\ra=\la T_{\alpha,\alpha',\beta,\beta'}\psi,\varphi\ra,\ \forall \psi,\varphi\in\cS(\rd).
    \end{equation*}
    The continuity of \eqref{sesq} ensure that $TP^{\beta'}Q^{\alpha'}$ is in the domain of $(P^{\beta}Q^{\alpha})^*=Q^{\alpha}P^{\beta}$, so we have that $Q^{\alpha}P^{\beta}TP^{\beta'}Q^{\alpha'}$ is well defined on $\cS(\rd)$ and bounded (w.r.t. the $L^2$ norm). Therefore $T_{\alpha,\alpha',\beta,\beta'}$ is its unique bounded extension on $L^2(\rd)$ and with abuse of notation, we will denote it by $Q^{\alpha}P^{\beta}TP^{\beta'}Q^{\alpha'}$, so that:\begin{equation}
        \|T\|_{\alpha,\alpha',\beta,\beta'}=\|Q^{\alpha}P^{\beta}TP^{\beta'}Q^{\alpha'}\|_{op}.
    \end{equation}
\end{remark}

The space $\cS(L^2)$ is a Fréchet space with the countable and separate family of seminorms $\{\|\cdot\|_{\a,\a',\b,\b'}\}$. Every Schwartz operator is a trace class operator (see Lemma 3.6 in \cite{KKW}), in particular, every Schwartz operator is an Hilbert-Schmidt operators and, as observed in \cite{KKW}, an equivalent family of seminorms inducing the topology on $\cS(L^2)$ is obtained by considering the Hilbert-Schmidt norm of $Q^{\alpha}P^{\beta}TP^{\beta'}Q^{\alpha'}$:\begin{equation}\label{eqseminorms}
    \|T\|_{\alpha,\alpha',\beta,\beta',2}:=\|Q^{\alpha}P^{\beta}TP^{\beta'}Q^{\alpha'}\|_{\cH\cS}.
\end{equation} The following characterization through the integral kernel holds (see \cite{KKW}, Proposition 3.7.)
\begin{proposition}\label{charSchwartzOp}
    Let $T\in\cB(L^2)$, then $T\in\cS(L^2)$ if and only if its integral kernet $K_T$ is a Schwartz function on $\rdd$. Moreover the map \begin{equation}\label{intkernisom}
        \cS(L^2)\ni T\longmapsto K_T\in\cS(\rdd)
    \end{equation}
    is a topological isomorphism. 
\end{proposition}

\subsection{Gelfand-Shilov spaces}
As anticipated in the introduction, Gelfand-Shilov spaces allow us to have a more precise measure of the decay of a function and its Fourier transform. Therefore, they are preferred to the Schwartz class in many problems concerning classical time-frequency analysis. 

\begin{definition}
    Let $s,r\geq0$, The Gelfand-Shilov space $\cS^{s}_{r}(\rd)$ is the set of all functions $f\in\cS(\rd)$ satisfying the condition:\begin{equation*}
        \|Q^{\alpha}P^{\beta}f\|_2\lesssim h^{|\alpha|+|\beta|}(\alpha!)^r(\beta!)^s,\quad \forall \alpha,\beta\in\bN^d.
    \end{equation*}
    For some constant $h>0$ independent of $\alpha$ and $\beta$.
\end{definition}
If we fix $h>0$, we obtain the subclasses $\cS^s_{r;h}(\rd)$ which are Banach spaces with the norm:\begin{equation}\label{Banachnorm}
    \|f\|_{\cS^s_{r;h}}:=\sup_{\al,\b\in\bN^d }\frac{\|Q^{\a}P^{\b}f\|_2}{h^{|\a|+|\b|}(\a!)^r(\b!)^s}.
\end{equation}
So, we have that $\cS^s_r(\rd)=\displaystyle\bigcup_{h>0}S^s_{r;h}(\rd)$ and we consider the inductive limit topology on $\cS^s_r(\rd)$.
The space $\cS^s_r(\rd)$ is nontrivial if and only if $s+r>1$ or $s+r=1$ with $s,r>0$. The Fourier transform is an topological isomorphism from $\cS^s_r(\rd)$ to $\cS_s^r(\rd)$, hence the spaces $\cS^s_s(\rd)$ are Fourier invariants. The following result is an equivalent restatement of Theorem 6.1.6 in \cite{NRbook}, providing some characterizations of Gelfand-Shilov spaces by using the nomenclature of position and momentum operators.

\begin{proposition}
    Let $s,r>0,\ s+r\geq1$. For $f\in\cS(\rd)$ the following conditions are equivalent:\begin{enumerate}
        \item There exists $\eps>0$ such that:\begin{equation}\label{charexp}
            |f(x)|\lesssim e^{-\eps|x|^{1/r}},\quad |\hat f(\xi)|\lesssim e^{-\eps|\xi|^{1/s}},\quad x,\xi\in\rd.
        \end{equation}
        \item There exists $h>0$ such that:\begin{equation}\label{char1}
            |Q^{\a}f(x)|\lesssim h^{|\a|}(\a!)^r,\quad |Q^{\b}\hat f(\xi)|\lesssim h^{|\b|}(\b!)^s,\quad \forall \a,\b\in\bN^d,\ \forall x,\xi\in\rd.
        \end{equation} 
        \item There exists $h>0$ such that:\begin{equation}\label{char2}
             \|Q^{\a}f\|_2\lesssim h^{|\a|}(\a!)^r,\quad \|Q^{\b}\hat f\|_2\lesssim h^{|\b|}(\b!)^s,\quad \forall \a,\b\in\bN^d.
        \end{equation}
       \item There exists $h>0$ such that:\begin{equation}\label{char2}
             \|Q^{\a}f\|_2\lesssim h^{|\a|}(\a!)^r,\quad \|P^{\b}f\|_2\lesssim h^{|\b|}(\b!)^s,\quad \forall \a,\b\in\bN^d.
        \end{equation}
        \item $f\in\cS^s_r(\rd)$.
        \item There exists $h>0$ such that:\begin{equation}\label{char3}
            \|Q^{\a}P^{\b}f\|_{\i}\lesssim h^{|\a|+|\b|}(\a!)^r(\b!)^s,\quad \forall \a,\b\in\bN^{d}.
        \end{equation}
    \end{enumerate}
\end{proposition}

\begin{remark}
    We underline that in the above equivalences, the constant $h$ may change from one assertion to the other.
\end{remark}

The mutual dependence between the constants in characterizations \eqref{char1} and \eqref{charexp} is contained in Proposition 2.4. of \cite{CNR2} reported below.

\begin{proposition}\label{fromhtoeps1}
 Consider $r > 0$ and
let $f$ be a continuous function on $\rd$. Then the following conditions are equivalent:
\begin{enumerate}
    \item There exists $\eps>0$ such that:\begin{equation}\label{charexp1}
            |f(x)|\lesssim e^{-\eps|x|^{1/r}},\quad x\in\rd.
        \end{equation}
    \item There exists $h>0$ such that:\begin{equation}\label{charpower}
            |Q^{\a}f(x)|\lesssim h^{|\a|}(\a!)^r,\quad \forall x\in\rd,\a\in\bN^d
        \end{equation} 
\end{enumerate}
Indeed, assuming \eqref{charexp1}, then \eqref{charpower} is satisfied with $h=(\frac{rd}{\eps})^r$. Vice versa, \eqref{charpower} implies \eqref{charexp1} for any $\eps<r(dh)^{-1/r}$. Also, the constant implicit in the notation $\lesssim$ in \eqref{charexp1}
depends only on the corresponding one in \eqref{charpower} and vice versa.
\end{proposition}

\subsection{Gelfand-Shilov spaces with fixed exponential rates}
According to Definition \ref{defepsgs}, $\eps-$Gelfand-Shilov classes $\cS^{s,\eps}_s(\rd)$ are defined by fixing the coefficient $\eps$ in Characterization \eqref{charexp} of $\cS^{s}_s(\rd)$. This yields a more refined description of the time–frequency localization properties of the function. 

It is clear from the definition that $\cS^{s,\eps}_s(\rd)\subset \cS^s_{s}(\rd)\,\,\mbox{ and}\quad\,\displaystyle\bigcup_{\eps>0}\cS^{s,\eps}_s(\rd)=\cS^s_{s}(\rd)$.
We changed the notation from \cite{CGPT} by placing the fixed coefficient $\eps$ at the upper index level to avoid ambiguity with the spaces $\cS^s_{s;h}$. However, the link between these two types of classes will be of deep interest to us and will be discussed in the next section.\ \\ \\ 
The separate time- and frequency-decay information in \eqref{epsgs} can be exploited to derive a single joint exponential control in phase space, as highlighted by Theorem \ref{thm12CGPT}. 

\subsection{Quantum harmonic analysis}

Given any $z \in \mathbb{R}^{2d}$ and an operator
$S\in\cB(L^2(\rd))$, the translation $\alpha_z(S)$ of $S$ by $z$ is defined by \eqref{optransl}. At the level of Weyl symbols, we have
\[
\alpha_z(R)=L_{T_z(a_R)},
\]
The central operation in QHA is the Fourier--Wigner transform
\[
\mathcal{F}_W:\cH\cS\to L^2(\mathbb{R}^{2d}),
\]
defined for every $S\in\cS^1$ as
\[
\mathcal{F}_W(S)(z)
:=
e^{-i\pi x\omega}
\operatorname{tr}\bigl(\pi(-z)S\bigr), \quad z=(x,\omega)\in\rdd
\]
and then extended by density to $\cH\cS$.
The Fourier--Wigner transform of an operator gives the operator’s spreading function. At a phase space level, it can be computed through the symplectic Fourier transform of the Weyl symbol:\begin{equation}\label{FWfromWeyl}
    \cF_W(S)=\cF_{\Omega}^{-1}\sigma_S=\cF_{\Omega}\sigma_S.
\end{equation}

In the classical QHA framework, one has the unitary representation $\a_z$ on
Hilbert-Schmidt operators. It acts on the Weyl symbol of an operator producing a translation by z in phase space, so the representation is not projective. Motivated by the time-frequency
analysis of functions, the representation $\gamma_{w,z}$, mentioned in \eqref{gammawz}, was defined in \cite{LuefMcN}, precisely:

\begin{definition}
Let $w = (w_1,w_2),\ z = (z_1,z_2)\in\mathbb{R}^{2d}$ and
$S\in \cH\cS.$
The representation $\gamma_{w,z}$ is then defined as
\[
\gamma_{w,z}(S):=\pi(z)S\pi(w)^*.
\]
\end{definition}

The representation $\gamma_{w,z}$ satisfies 
\[
\gamma_{w',z'}
\bigl(
\gamma_{w,z}(S)
\bigr)
=
e^{-2\pi i(z_1'\cdot z_2-w_1'\cdot w_2)}
\gamma_{w+w',z+z'}(S).
\]

The action of $\gamma_{w,z}$ on the rank-one operator $S=f\otimes g$ is given by
\[
\gamma_{w,z}(f\otimes g)
=
(\pi(z)f)\otimes(\pi(w)g).
\]

Given our representation $\gamma$ on the Hilbert-Schmidt operators, it is natural to consider the matrix coefficient of $\gamma$. As the Hilbert-Schmidt operators form a Hilbert space, we can consider the matrix coefficients weakly, and denote the resulting form by $Q$, as the Polarized Cohen’s class:

\begin{definition}
Given $S,T\in \cH\cS$, the Polarized Cohen’s class is given by the function $Q_S T :\mathbb{R}^{4d}\to\mathbb{C}$
defined as
\[
Q_S T(w,z)
:=
\langle T,\gamma_{w,z}(S)\rangle_{\cH\cS}.
\]
\end{definition}

\begin{example}
Let $S=f\otimes g$ and $T=\psi\otimes\phi$. Then
\begin{align*}
Q_{f\otimes g}(\psi\otimes\phi)(w,z)
=&
\langle \psi\otimes\phi,\gamma_{w,z}(f\otimes g)\rangle_{\cH\cS}\\
=&
\operatorname{tr}
\bigl(
(\psi\otimes\phi)\pi(w)(f\otimes g)^*\pi(z)^*
\bigr)\\
=&V_f\psi(z)\cdot \overline{V_g\phi(w)},
\end{align*}
as we would expect for a polarized version of the rank-one Cohen’s class (spectrogram).
\end{example}

The polarized Cohen’s class is not only a linear form but also an isometry and a Quantum time-frequency analysis version of the Moyal's identity holds

\begin{proposition}
Let $S\in \cH\cS$ with $\|S\|_{\cH\cS}=1.$ Then $Q_S : \cH\cS\to L^2(\mathbb{R}^{4d})$ is an isometry. More generally, for $R,S,T,W\in \cH\cS$,

\[
\la Q_R(S),Q_T(W)\ra_{L^2(\mathbb{R}^{4d})}
=
\la T,R\ra_{\cH\cS}\cdot
\la S,W\ra_{\cH\cS}.
\]
\end{proposition}

For the Fourier--Wigner transform, we can compute $Q_ST$ at the phase-space level by passing to the Weyl symbols.
\begin{proposition}\label{Keyprop}
    For $S,T\in\cH\cS$ and $w,z\in\rdd$,\begin{equation}\label{STFTforCohen}
        Q_ST(w,z)=e^{-i\pi (z_1-w_1)(z_2+w_2)}V_{\sigma_S}\sigma_T(U(w,z)),
    \end{equation}
    where \begin{equation*}
        U(w,z)=U(w_1,w_2,z_1,z_2):=(\frac{w_1+z_1}{2}, \frac{w_2+z_2}{2},z_2-w_2,w_1-z_1).
    \end{equation*}
\end{proposition}
\begin{proof}
    First, we compute the expression of $\sigma_{\gamma_{w,z}}(S)$, to do that we start from the explicit expression for  $K_{\gamma_{w,z}(S)}$: $\forall f,g\in \lrd$, \begin{align*}
        \la \gamma_{w,z}(S)f,g\ra=\la \pi(z)S\pi(w)^*f,g\ra=&\la S\pi(w)^*f,\pi(z)^*g\ra \\
        =&\la K_S,\pi(z)^*g\otimes \overline{\pi(w)^*f}\ra.
    \end{align*}
    We observe that \begin{align*}
        \overline{\pi(w)^*f(t)}=\overline{e^{-2\pi i w_1w_2}\pi(-w)f(t)}=&e^{2\pi i w_1w_2} e^{2\pi i w_2 t}\overline{f(t+w_1)}\\
        =& e^{-2\pi i w_1(-w_2)}\pi (-(w_1,-w_2))\overline{f}(t)\\
        =&\pi(w_1,-w_2)^*\overline{f}(t).
    \end{align*}
This gives \begin{align*}
\la K_S,\pi(z)^*g\otimes \overline{\pi(w)^*f}\ra=& \l K_S, { \pi(z_1,z_2)^*g\otimes \pi(w_1,-w_2)^* \overline f }\ra\\
=&\la K_S, { \pi (z_1,w_1,z_2,-w_2)^*(g\otimes \overline{f})}\ra\\
=& \la \pi (z_1,w_1,z_2,-w_2)K_S,g\otimes \overline{f}\ra,
\end{align*}

where we used the following fact:

\begin{align*}
   \bigg(\pi(z_1,z_2)^*g\otimes \pi(w_1,-w_2)^*\overline{f}\bigg)(x,y)=&e^{-2\pi i z_1z_2}\pi(-z)g(x)e^{2\pi i w_1w_2}\pi(-w_1,w_2)\overline{f(y)}\\
   =& e^{-2\pi i (z_1z_2-w_1w_2)}e^{-2\pi i z_2x}g(x+z_1)e^{2\pi i w_2 y}\overline{f(y+w_1)}\\
   =& e^{-2\pi i ((z_1,z_2)(w_1,-w_2)}e^{2\pi i ((-z_2,w_2)(x,y))}g(x+z_1)\overline{f(y+w_1)}\\
   =&e^{-2\pi i ((z_1,z_2)(w_1,-w_2)}\pi (-z_1,-w_1,-z_2,w_2)(g\otimes \overline{f})(x,y)\\
   =& \pi (z_1,w_1,z_2,-w_2)^*(g\otimes \overline{f})(x,y).
\end{align*}

Consequently, we obtain \[
K_{\gamma_{w,z}(S)}(x,y)=\pi (z_1,w_1,z_2,-w_2)K_S(x,y)=e^{2\pi i (z_2x-w_2y)}K_S(x-z_1,y-w_1).
\]
By Equation \eqref{kerneltoweyl},\begin{align*}
    \sigma_{\gamma_{w,z}(S)}&(x,\xi)=\int_{\rd}K_{\gamma_{w,z}(S)}(x+\tfrac{t}{2},x-\tfrac{t}{2})e^{-2\pi i\xi t}dt\\
    =&e^{2\pi i (z_2-w_2)x}\int_{\rd}K_S(x+\tfrac{t}{2}-z_1,x-\tfrac{t}{2}-w_1)e^{-2\pi i (\xi-\tfrac{(z_2+w_2)}{2})t}dt.\\
    =&e^{2\pi i (z_2-w_2)x}e^{-2\pi i (\xi-\tfrac{(z_2+w_2)}{2})(z_1-w_1)}\\\times &\int_{\rd} K_S(x-\tfrac{(z_1+w_1)}{2}+\tfrac{\tau}{2},x-\tfrac{(z_1+w_1)}{2}-\tfrac{\tau}{2})e^{-2\pi i (\xi-\tfrac{(z_2+w_2)}{2})\tau}d\tau.
\end{align*}
Where in the last line we used the change of variable $\tau:=t-z_1+w_1$, all integrals are to be understood in the weak sense and all identities are to be understood as identities between $\lrdd$ functions. So, we recognize that \begin{align*}
    \sigma_{\gamma_{w,z}(S)}(x,\xi)&=e^{2\pi i (z_2-w_2)x}e^{-2\pi i (\xi-\tfrac{(z_2+w_2)}{2})(z_1-w_1)}\sigma_S(x-\tfrac{(z_1+w_1)}{2},\xi-\tfrac{(z_2+w_2)}{2})\\
    =& e^{i\pi (z_2+w_2)(z_1-w_1)}e^{2\pi i (z_2-w_2)x}e^{2\pi i (w_1-z_1)\xi}\sigma_S(x-\tfrac{(z_1+w_1)}{2},\xi-\tfrac{(z_2+w_2)}{2})\\
    =& e^{i\pi (z_2+w_2)(z_1-w_1)}\pi (U(w,z))\sigma_S(x,\xi).
\end{align*}
Finally, \begin{align*}
    Q_ST(w,z)=\la T,\gamma_{w,z}(S)\ra=&\la \sigma_T,\sigma_{\gamma_{w,z}(S)}\ra_{\lrdd}\\
    =& e^{-i\pi (z_2+w_2)(z_1-w_1)}\la \sigma_T, \pi(U(w,z))\sigma_S\ra\\
    =&e^{-i\pi (z_2+w_2)(z_1-w_1)}V_{\sigma_S}\sigma_T(U(w,z)).
\end{align*}
\end{proof}

\section{Technical results}

\subsection{Upper bound on the exponential rate for functions in $\cS^s_{s;h}(\rd)$} Let $f$ be a Schwartz function on $\rd$.
It is evident from Proposition \ref{fromhtoeps1} that if conditions of type \eqref{char1} hold for $f$ for a fixed coefficient $h>0$, then we can find an upper bound for the exponential decay rate for $f$ and its Fourier transform. We aim to apply the same reasoning to functions $f\in\cS^s_{s;h}(\rd)$, i.e. functions satisfying:
\begin{equation*}
    \|Q^{\a}P^{\b}f\|_2\lesssim h^{|\a|+|\b|}(\a!)^s(\b!)^s,\quad \forall \a,\b\in\bN^d,
\end{equation*}
for a fixed $h>0.$

We present a detailed proof of the following lemma retracing most of the technical steps appearing in the proof of [\cite{NRbook}, Theorem 6.1.6.]. In addition, we focus our attention to the estimate of the constants raised to power $|\a|+|\b|$.
\begin{lemma}\label{fromhtoeps2}
    Let $h>0$, $s\geq 1/2$. If $f\in\cS^{s}_{s;h}(\rd)$, then $f$ satisfies: \begin{equation}
         | f(x)|\lesssim e^{-\eps|x|^{1/s}},\quad  |\hat f(\xi)|\lesssim e^{-\eps|\xi|^{1/s}},\quad x,\xi\in\rd,
    \end{equation}
    for every $\eps<s(d2^{\max\{1,s\}}h)^{-1/s}=:s(dC_{s,h})^{-1/s}$. Or, in other words,\begin{equation*} f\in \displaystyle\bigcap_{\eps<s(dC_{s,h})^{-1/s}}\cS^{s,\eps}_s(\rd).\end{equation*}
\end{lemma}

\begin{proof}
Let $\a,\b\in\bN^d$, the first step is to estimate $\|Q^{\a}P^{\b}f\|_{\i}$. Since $Q^{\a}P^{\b}f\in\cS(\rd)\subseteq H^{d+1}(\rd)$, the Sobolev embedding theorem implies:\begin{align*}
    \|Q^{\a}P^{\b}f\|_{\i}\lesssim \|Q^{\a}P^{\b}f\|_{H^{d+1}}=\displaystyle\sum_{|\gamma|\leq d+1}\|\partial^{\gamma}(Q^{\a}P^{\b}f)\|_2=\frac{1}{(2\pi)^{|\b|}}\displaystyle\sum_{|\gamma|\leq d+1}\|\partial^{\gamma}(Q^{\a}\partial^{\b}f)\|_2.
\end{align*}  
By the Leibniz rule and the triangular inequality we get\begin{align*}
    \|Q^{\a}P^{\b}f\|_{\i}\lesssim &\frac{1}{(2\pi)^{|\b|}}\displaystyle\sum_{|\gamma|\leq d+1}\displaystyle\sum_{\delta\leq \a,\delta\leq \gamma} \binom{\a}{\delta}\binom{\gamma}{\delta}\delta!\|(Q^{\a-\delta}\partial^{\b+\gamma-\delta}f)\|_2\\
    =&\displaystyle\sum_{|\gamma|\leq d+1}\displaystyle\sum_{\delta\leq \a,\delta\leq \gamma} (2\pi)^{|\gamma|-|\delta|}\binom{\a}{\delta}\binom{\gamma}{\delta}\delta!\|(Q^{\a-\delta}P^{\b+\gamma-\delta}f)\|_2\\
    \lesssim& \displaystyle\sum_{|\gamma|\leq d+1}\displaystyle\sum_{\delta\leq \a,\delta\leq \gamma} (2\pi)^{|\gamma|-|\delta|}\binom{\a}{\delta}\binom{\gamma}{\delta}\delta!h^{|\a|+|\b|}h^{|\gamma|-2|\delta|}[(\a-\delta)!]^s[(\b+\gamma-\delta)!]^s\\
    \lesssim& \displaystyle\sum_{|\gamma|\leq d+1}(2\pi)^{|\gamma|}\displaystyle\sum_{\delta\leq \a,\delta\leq \gamma} \binom{\a}{\delta}\binom{\gamma}{\delta}h^{|\a|+|\b|}h^{|\gamma|}[(\a)!]^s[(\b+\gamma)!]^s\\
    \lesssim& \bigg(\displaystyle\sum_{|\gamma|\leq d+1}(2\pi)^{|\gamma|}2^{(s+1)|\gamma|}h^{|\gamma|}(\gamma!)^s\bigg)\bigg(\displaystyle\sum_{\delta\leq \a} \binom{\a}{\delta}\bigg)h^{|\a|+|\b|}2^{s|\b|}(\a !)^s(\b !)^s.
\end{align*} 
Where, in the last line we used the standard combinatorial inequalities\begin{align*}
    &(\b+\gamma)!\leq 2^{|\b|+|\gamma|}(\be!)(\gamma!),\quad \forall \b,\gamma\in\bN^d,\\
    & \binom{\gamma}{\delta}\leq 2^{|\gamma|},\quad \forall \delta\leq \gamma
\end{align*}
and the factor $h^{-2|\delta|}\delta!$ can be absorbed in the inequality constant since $\delta!$ can be controlled by $(d+1)!$ from above.
Moreover, the term:\begin{equation*}
    \displaystyle\sum_{|\gamma|\leq d+1}(2\pi)^{|\gamma|}2^{(s+1)|\gamma|}h^{|\gamma|}(\gamma!)^s
\end{equation*}
is a constant independent of $\a$ and $\b$, and $\displaystyle\sum_{\delta\leq \a} \binom{\a}{\delta}=2^{|\a|}$, therefore we obtain the estimate:\begin{align}
    \|Q^{\a}P^{\b}f\|_{\i}&\lesssim 2^{|\a|+s|\b|}h^{|\a|+\b|}(\a!)^s(\b!)^s\\
    &\lesssim (2^{\max\{1,s\}}h)^{|\a|+\b|}(\a!)^s(\b!)^s,\quad \forall \a,\b\in\bN^d.\label{estnorminf}
\end{align}
By the preceding inequality we have
\begin{equation*}
    |Q^{\a}f(x)|\lesssim (2^{\max\{1,s\}}h)^{|\a|}(\a!)^s,\quad \forall x\in\rd, \a\in\bN^d,
\end{equation*}
and by Proposition \ref{fromhtoeps1},\begin{equation*}
    |f(x)|\lesssim e^{-\eps|x|^{1/s}},\quad \forall x\in\rd,
\end{equation*}
for any $\eps<s(d2^{\max\{1,s\}}h)^{-1/s}$. Now, it remains to prove the estimate for $\hat f$:\begin{align*}
    |Q^{\b}\hat f(\xi)|=|\widehat{P^\b f}(\xi)|&\leq \|\widehat{P^\b f}\|_{\i}\\
    &\leq \|P^\b f\|_1\\
    &=\int_{\rd}|P^\b f(x)|(1+|x|)^{N}(1+|x|)^{-N}dx,
\end{align*}
where we chose an arbitrary integer $N>d$ so that $(1+|\cdot|)^{-N}\in L^1(\rd)$. By H\"older's inequality

\begin{align*}
\int_{\rd}|P^{\b}f(x)|(1+|x|)^{N}(1+|x|)^{-N}dx&\leq\|(1+|\cdot|)^{N}P^{\b}f\|_{\i}\|(1+|\cdot|)^{-N}\|_1\\
&\lesssim \|(1+|\cdot|)^{N}P^{\b}f\|_{\i}\\
&\lesssim  (2^{\max\{1,s\}}h)^{|\b|}(\b!)^s,\quad \forall \b\in\bN^d.
\end{align*}
The last inequality follows from the estimate \eqref{estnorminf}. Finally, by Proposition \ref{fromhtoeps1} we get the exponential control: \begin{equation*}
    |\hat f(\xi)|\lesssim e^{-\eps|\xi|^{1/s}},\quad \forall x\in\rd,\ \forall \eps<s(d2^{\max\{1,s\}}h)^{-1/s}.
\end{equation*}
This concludes the proof.
\end{proof}

Theorem \ref{thm12CGPT} shows that it is possible to find an upper bound for the exponential decay rate of the STFT $V_gf$ by assuming that $f,g\in\cS^{s,\eps}_s(\rd)$. This assumption can be rewritten as \begin{equation*}
    f,g\in\cS^{s,\eps}_s(\rd)=\displaystyle\bigcap_{\eps'\leq\eps}\cS^{s,\eps'}_{s}(\rd)
\end{equation*}
Here, we are more interested in working in the context of $\cS^s_{s;h}(\rd)$ spaces, which means working within arbitrary intersections of $\cS^{s,\eps}_s(\rd)$ spaces with a strict upper bound on $\eps$ as shown by the previous lemma. For this reason, we present the following variant of Theorem \ref{thm12CGPT}.

\begin{lemma}\label{stftdecay2}
    Let $s\geq1/2, \tilde{\eps}>0$. If $f,g\in\displaystyle\bigcap_{\eps<\tilde{\eps}}\cS^{s,\eps}_s(\rd)$, then $V_gf\in\displaystyle\bigcap_{\delta<\tilde{\delta}}\cS^{s,\delta}_s(\rdd)$, where \begin{equation}\label{stsftup}
        \tilde{\delta}=\begin{cases}
            \tilde{\eps}/4,\quad &s=1/2\\
            2^{1-\frac{3}{2s}}\tilde{\eps},\quad &1/2<s<1\\
            2^{-\frac{1}{2s}}\tilde{\eps},\quad &s\geq 1.
        \end{cases}
    \end{equation}
\end{lemma}

\begin{proof}
    Fix an arbitrary $\ell\in(0,\tilde{\eps})$, then $f,g\in\cS^{s,\tilde{\eps}-\ell}_s(\rd)$. By Theorem \ref{thm12CGPT}, $V_gf\in\displaystyle\bigcap_{\delta<\delta_{\ell}}\cS^{s,\delta}_s(\rdd)$, where\begin{equation*}
        \delta_{\ell}=\begin{cases}
            \tilde{\eps}/4-\ell/4,\quad &s=1/2\\
            2^{1-\frac{3}{2s}}\tilde{\eps}-2^{1-\frac{3}{2s}}\ell,\quad &1/2<s<1\\
            2^{-\frac{1}{2s}}\tilde{\eps}- 2^{-\frac{1}{2s}}\ell,\quad & s\geq 1.
        \end{cases}
    \end{equation*}
    Since this holds for arbitrarily small $\ell\in(0,\tilde{\eps})$, we obtain the claimed assertion.
\end{proof}

\subsection{The action of $\cF_2\cT$ on $\eps$-Gelfand-Shilov classes}
The linear unitary operator $\cF_2\cT\in\cU(L^2(\rdd))$ is of particular interest, since it connects integral kernels to Weyl symbols of Hilbert-Schmidt operators, as highlighted in equation \eqref{kerneltoweyl}. It belongs to the class of the so-called metaplectic operators (for an in-depth treatment, we refer the reader to \cite{Folland1}). The action of metaplectic operators on the $\eps-$Gelfand-Shilov classes was largely studied in \cite{CGPT}. However, when the metaplectic operator has a simple structure, proceeding by explicit calculation yields in fact sharper results.
For simplicity, we treat $\cF_2$ and $\cT$ separately.$\cT$ is a linear unitary change of variable, so its behavior is trivially understood. For the sake of completeness, we report the details below.
\begin{lemma}\label{lemmaT}
   Let $s\geq 1/2$, $\eps>0$. If $F\in\cS^{s,\eps}_s(\rdd)$, then $\cT F\in\cS^{s,2^{-1/2s}\eps}_s(\rdd) $.
\end{lemma}

\begin{proof}
    We recall that:\begin{equation*}
        \cT F(z)=F(Mz),\quad \forall z\in\rdd,
    \end{equation*}
    where $M=\begin{pmatrix}
        I&1/2 I\\I& -1/2I
    \end{pmatrix}$. An elementary computation shows that the spectral norm of $M$ and $M^{-1}$ is $\sqrt{2}$, respectively. Hence, 
    \begin{equation*}
        |Mz|^{1/s},|M^{-T}z|^{1/s}\geq 2^{-1/2s}|z|^{1/s},\quad \forall z\in\rdd.
    \end{equation*}
    Finally we get \begin{align*}
        &|\cT F(z)|=|F(Mz)|\lesssim e^{-\eps|Mz|^{1/s}}\lesssim e^{-\eps 2^{-1/2s}|z|^{1/s}},\quad \forall z\in\rdd,\\
        & |\widehat{\cT F}(\eta)|=|\widehat{F}(M^{-T}\eta)|\lesssim e^{-\eps 2^{-1/2s}|\eta|^{1/s}},\quad \forall \eta\in\rdd.
    \end{align*}
    That is, $\cT F\in\cS^{s,2^{-1/2s}\eps}_s(\rdd)$.
\end{proof}

\begin{lemma}\label{lemmaF2}
     Let $s\geq 1/2$, $\eps>0$. If $F\in\cS^{s,\eps}_s(\rdd)$, then $\cF_2F\in\cS^{s,2^{1/2s-2}\eps}_s(\rdd)$.
\end{lemma}

\begin{proof}
    First we estimate $|\cF_2F|$. Since $F\in\cS^
    {s,\eps}_s(\rdd)$, \begin{align*}
        |\cF_2F(x,\xi)|=|\int_{\rd}F(x,y)e^{-2\pi i y\xi}dy|\leq \int_{\rd}|F(x,y)|dy\lesssim\int_{\rd}e^{-\eps|(x,y)|^{1/s} }dy.
    \end{align*}
    Now, it follows by elementary calculus that:\begin{equation}\label{ineq1}
        \inf_{x,y\in\rd\setminus\{0\}}\frac{(|x|^2+|y|^2)^{1/2s}}{|x|^{1/s}+|y|^{1/s}}=\inf_{t>0}\frac{(1+t^2)^{1/2s}}{1+t^{1/s}}=2^{1/2s-1},\quad \forall s\geq 1/2,
    \end{equation}
    hence, \begin{equation*}
        |(x,y)|^{1/s}\geq 2^{1/2s-1}(|x|^{1/s}+|y|^{1/s}),\quad \forall x,y\in\rd,\forall s\geq 1/2
    \end{equation*}
    and the estimate in the first line becomes:\begin{equation*}
         |\cF_2F(x,\xi)|\lesssim \int_{\rd}e^{-2^{1/2s-1}\eps|x|^{1/s}}e^{-2^{1/2s-1}\eps|y|^{1/s}}dy\lesssim e^{-2^{1/2s-1}\eps|x|^{1/s}},\quad \forall x,\xi\in\rd.
    \end{equation*}
    Analogously,\begin{align*}
        |\cF_2 F(x,\xi)|=|(\cF_1^{-1}\cF_1\cF_2 F)(x,\xi)|=&|\cF_1^{-1}\widehat F(x,\xi)|\\
        =&|\int_{\rd}\widehat F(\omega,\xi)e^{2\pi i x\omega}d\omega|\\
        \leq& \int_{\rd} |\widehat F(\omega,\xi)|d\omega\\
        \lesssim &\int_{\rd}e^{-\eps|(\omega,\xi)|^{1/s}}d\omega\\
        \lesssim & e^{-2^{1/2s-1}\eps|\xi|^{1/s}},\quad \forall x,\xi\in\rd.
    \end{align*}
    By combining the two estimates for $|\cF_2 F|$ we obtain:\begin{equation}\label{estF2}
        |\cF_2 F(x,\xi)|^2\lesssim e^{-2^{1/2s-1}\eps(|x|^{1/s}+|\xi|^{1/s})}\lesssim e^{-2^{1/2s-1}\eps|(x,\xi)|^{1/s}},\quad \forall x,\xi\in\rd.
    \end{equation}
    For the Fourier transform of $\cF_2 F$ we observe that $ |\widehat{\cF_2 F}(\omega,y)|=|\cF_1\cF_2^2 F(\omega,y)|=|\cF_1 F(\omega,-y)|,\quad \forall \omega,y\in\rd $. So, retracing the previous computations, we get:\begin{equation}\label{estFF2}
        |\widehat{\cF_2 F}(\omega,y)|^2\lesssim e^{-2^{1/2s-1}\eps|(\omega,y)|^{1/s}},\quad \forall \omega, y\in\rd.
    \end{equation}
    In conclusion, taking the square root of \eqref{estF2} and \eqref{estFF2} yields the desired assertion.
\end{proof}

Together, Lemma \ref{lemmaT} and Lemma \ref{lemmaF2}, lead us to the following corollary

\begin{corollary}\label{decF2T}
    Let $s\geq 1/2$, $\eps>0$. If $F\in\cS^{s,\eps}_s(\rdd)$, then $\cF_2\cT F\in\cS^{s,\eps/4}_s(\rdd)$.
\end{corollary}

Another way to study the exponential confinement of $\cF_2\cT f$ is provided by Proposition 5.5 in \cite{CGPT} and Theorem 3 in \cite{Corrige}. We state them here in a unified way adapted to the specific case of the metaplectic operator $\cF_2\cT$. 

\begin{proposition}\label{decF2T1}
    Let $s\geq 1/2, \eps>0$. If $f\in\cS^{s,\eps}_s(\rdd)$, then $\cF_2\cT f\in \cS^{s,\delta}_s(\rdd)$ for every $\delta=\delta(\eps,s,d)>0$ satisfying:\begin{equation}\label{deltaconditions}
        \begin{cases}
            \delta= \eps/8,\quad &s=1/2,\\
            \delta< 2^{1-2/s}\eps,\quad & 1/2<s<1,\\
            \delta< 2^{1/s}\frac{1}{32\sqrt{d}}\eps ,\quad & s\geq 1.
        \end{cases}
    \end{equation}
\end{proposition}

\begin{remark}
    A comparison between Corollary \ref{decF2T} and Proposition \ref{decF2T1} underlines that in most cases, the first one provides a better result. However, there are some scenarios in which the last proposition is preferable: \begin{itemize}

        \item If $s\in(1/2,1)$, we observe that the Proposition \ref{decF2T1} yields a stronger result than  Corollary \ref{decF2T} if and only if :\begin{align*}
            2^{1-2/s}\eps >\eps/4,
        \end{align*}
        and this happens if and only if $s\in (2/3,1)$

        \item If $s\geq 1$ or $s=1/2$, then, Corollary \ref{decF2T} dominates Proposition \ref{decF2T1}.
        
    \end{itemize} 
\end{remark}
Hence, if we want to exploit the preceding results most sharply, we can combine them into one proposition.

\begin{proposition}\label{finaldecay}
    Let $s\geq 1/2,\ \eps>0$. If $f\in\cS_s^{s,\eps}(\rdd)$, then $\cF_2\cT f\in\cS^{s,\z}_s(\rdd)$ for every $\z=\z(\eps,s)>0$ satisfying:\begin{equation}\label{zeta}
        \begin{cases}
        
       \z(\eps,s)< 2^{1-2/s}\eps,\quad &s\in(2/3,1) \\ 
        \z(\eps,s)=\eps/4,\quad &otherwise.
    \end{cases}
    \end{equation}
\end{proposition}

We stress that throughout our study of the operator $\cF_2\cT$, $d$ denotes half of the dimension. 
\begin{remark}\label{finaldecayrmk}
    It is possible to extend Proposition \ref{finaldecay} to $f\in\displaystyle\bigcap_{\eps<\tilde{\eps}}\cS^{s,\eps}_s(\rdd)$ simply by replacing the equality with a strict inequality in \eqref{zeta}.
\end{remark}

\section{Gelfand-Shilov operators}
\begin{definition}
    Let $s,r\geq0$. The Gelfand-Shilov space of operators $\cS^s_r(L^2)$ is the set of all operators $T\in\cS(L^2)$ satisfying the condition:\begin{equation}\label{Gevreyop}
        \|Q^{\a}P^{\b}TP^{\b'}Q^{\a'}\|_{\cH\cS}\lesssim h^{|\a \vee \a'| +|\b\vee\b'|}\big((\a\vee\a')!\big)^r\big((\b\vee\b')!\big)^s,\quad \forall \a,\a',\b,\b'\in\bN^d.
    \end{equation}
    For some constant $h>0$ independent of $\a,\a',\b,\b'$.
\end{definition}

\begin{proposition}\label{charGSop}
    Let $T\in\cS(L^2),$ then $T\in\cS^s_r(L^2)$ if and only if $K_T\in\cS^s_r(\rdd)$
\end{proposition}
\begin{proof}
    By Proposition \ref{charSchwartzOp} we have that $K_T\in\cS(\rdd)$, moreover, for all $f,g\in\cS(\rd)$\begin{align*}
        \la Q^{\a}P^{\b}TP^{\b'}Q^{\a'}f,g\ra=&\la TP^{\b'}Q^{\a'}f,P^{\b}Q^{\a}g\ra\\
        =&\la K_T,P^{\b}Q^{\a}g\otimes\overline{ P^{\b'}Q^{\a'}f}\ra\\
        =&(-1)^{|\b'|} \la K_T, P^{\b\vee\b'}Q^{\a\vee\a'}(g\otimes \overline{f})\ra\\
        =&(-1)^{|\b'|} \la Q^{\a\vee\a'}P^{\b\vee\b'}K_T,g\otimes \overline{f}\ra.
    \end{align*} 
    Where the term $(-1)^{|\b'|}$ appears due to our convention for $P_j=(2\pi i)^{-1}\partial_j$. Therefore, by density of span$\{f\otimes g|\ f,g\in\cS(\rd)\}$ in $\lrdd$ we see that $(-1)^{|\b'|}Q^{\a\vee\a'}P^{\b\vee\b'}K_T$ is the integral kernel of $Q^{\a}P^{\b}TP^{\b'}Q^{\a'}$. So, 
    \eqref{Gevreyop} is equivalent to ask that \begin{equation*}
        \|Q^{\a\vee\a'}P^{\b\vee\b'}K_T\|_2\lesssim h^{|\a \vee \a'| +|\b\vee\b'|}\big((\a\vee\a')!\big)^r\big((\b\vee\b')!\big)^s,\quad \forall \a,\a',\b,\b'\in\bN^d.
    \end{equation*}
    Since every multi-index $\gamma\in\bN^{2d}$ can be written as $\gamma=(\gamma_1,\dots,\gamma_d,\gamma_{d+1}\dots,\gamma_{2d})=(\gamma_1,\dots,\gamma_d)\vee(\gamma_{d+1}\dots,\gamma_{2d}):=\gamma'\vee\gamma''$ with $\gamma',\gamma''\in\bN^d$, then the previous condition holds if and only if $K_T\in\cS^s_r(\rdd)$.
\end{proof}

\begin{definition}
    Let $s,r\geq 0$, $h>0$. The class $\cS^s_{r;h}(L^2)$ is the set of all operators $T\in\cS^s_r(L^2)$ satisfying the condition \eqref{Gevreyop} for the fixed constant $h$. Equivalently, $\cS^s_{r;h}(L^2)$ is the set of all $T\in\cS^s_r(L^2)$ satisfying:\begin{equation}\label{GSopfixedconst}
        \|T\|_{\cS^s_{r;h}(L^2)}:=\displaystyle\sup_{\a,\a',\b,\b'\in\bN^d}\frac{\|Q^{\a}P^{\b}TP^{\b'}Q^{\a'}\|_{\cH\cS}}{h^{|\a \vee \a'| +|\b\vee\b'|}\big((\a\vee\a')!\big)^r\big((\b\vee\b')!\big)^s}<\i
    \end{equation}
\end{definition}

\begin{remark}\label{kernelrmk}
    By the same argument of the proof of Proposition \ref{charGSop} we have that $T\in\cS^s_{r;h}(L^2)$ if and only if $K_T\in\cS^s_{r;h}(\rdd)$ and 
    \begin{equation}\label{eqnorm1}
        \|T\|_{\cS^s_{r;h}(L^2)}=\|K_T\|_{\cS^s_{r;h}}.
    \end{equation}
\end{remark}

\begin{proposition}
     $(\cS^s_{r;h}(L^2),\|\cdot\|_{\cS^s_{r;h}(L^2)})$ is a Banach space and the map \begin{equation*}\cS^s_{r;h}(L^2)\ni T\mapsto K_T\in \cS^s_{r;h}(\rdd)\end{equation*} is an isometric isomorphism.
\end{proposition}

\begin{proof}
    The statement is a consequence of the completeness of the normed space $\cS^s_{r;h}(\rdd)$ and the identity \eqref{eqnorm1}.
\end{proof}

Therefore, in analogy to the classical Gelfand-Shilov spaces we have that $\cS^s_r(L^2)$ can be written as an union of Banach spaces: \begin{equation*}
    \cS^s_r(L^2)=\bigcup_{h>0}\cS^s_{r;h}(L^2).
\end{equation*}
We consider on $\cS^s_r(L^2)$ the inductive limit topology. Since $\cS^s_{r;h}(L^2)$ is isometrically isomorphic to $\cS^s_{r;h}(\rdd)$ for every $h>0$ it turns out that the mapping: $\cS^s_{r}(L^2)\ni T\mapsto K_T\in \cS^s_{r}(\rdd)$ is a topological isomorphism.

The exponential decay of the Weyl symbol of $S\in \cS^s_{s;h}(L^2)$ stated in Theorem \ref{Weyldecayprop} is a direct application of the results contained in Section 3.

\subsection*{\textbf{Proof of Theorem \ref{Weyldecayprop}}}
   By combining Remark \ref{kernelrmk} and Lemma \ref{fromhtoeps2} we have $
        K_S\in \bigcap_{\eps<s(2d C_{s,h})^{-1/s}}\cS^{s,\eps}_s(\rdd)$, with $C_{s,h}=2^{\max\{1,s\}}h$. Now, we recall that \begin{equation*}
            \sigma_S=\cF_2\cT K_S,
        \end{equation*}
hence, we conclude by Remark \ref{finaldecayrmk}.

\begin{remark}
    The recent work by Garg and Thangavelu \cite {ThangaveluQHO} has drawn attention to the use of Hilbert–Schmidt orthonormal bases constructed through the quantization of suitable dilations of Hermite functions. In particular, in \cite{ThangaveluQHO} the authors provide a characterization of Schwartz operators in terms of their coefficients with respect to the aforementioned bases. On the other hand, a characterization of the Gelfand–Shilov space $\cS^s_s(\rd)$ via Hermite expansions is provided in \cite{Gramchev}. Consequently, by quantization procedure, one can obtain an analogous result for the class of operators $\cS^s_s(L^2)$.\\ \ \\
    The one dimensional Hermite functions are defined as:\[
    \psi_k(t):=(\pi^{1/2}2^k k!)^{-1/2}e^{-t^2/2}H_k(t),\quad H_k(t):=(-1)^k e^{t^2} (\frac{d}{dt})^k (e^{-t^2}),\quad t\in \bR, k\in \bN.
    \]

    The $d-$dimensional Hermite functions are given by\[
    \Psi_\gamma(x):=\prod_{j=1}^d \psi_{\gamma_j}(x_j),\quad x=(x_1,\dots,x_d)\in\rd, \gamma\in\bN^d.
    \]

   The set $ \{\Psi_{\gamma}\}_{\gamma\in\bN^d}$  forms an orthonormal basis of $L^2(\rd)$, for all dimensions $d\geq 1$. Since the Weyl quantization map $\sigma\mapsto L_{\sigma}$ is unitary from $L^2(\rdd)$ to $\cH\cS$, then the set $\{L_{\Psi_\gamma}\}_{\gamma\in\bN^{2d}}$ forms an orthonormal basis for $\cH\cS$ and for $T\in\cH\cS$ we have the Hermite expansion:\begin{equation*}
       T=\sum_{\gamma\in\bN^{2d}}\la T, L_{\Psi_\gamma}\ra_{\cH\cS}L_{\Psi_\gamma}=:\sum_{\gamma\in\bN^{2d}} a_{\gamma}L_{\Psi_\gamma}.
   \end{equation*}

   \begin{theorem}[Theorem 2.1., \cite{Gramchev}]
      Let $1/2\leq s<r$. Consider the set $X$ of all functions $f\in\cS^r_s(\rd)$ such that their Hermite expansion $f=\displaystyle\sum_{\kappa\in\bN^d}\la f,\Psi_{\kappa}\ra_{L^2}\Psi_{\kappa}$ within $\cS^r_r(\rd)$ is convergent in the sense of the topology of $\cS^r_s(\rd)$. If for every $f\in X$ there exist positive constants $C_f,\ c_f$ and $s_f$ $s.t.$ \[
      |\la f,\Psi_{\kappa}\ra_{L^2}|\leq C_f e^{-c_f|\kappa|^{s_f}},\quad \kappa\in\bN^d.
      \]
      Then, the inequality holds for $s_f=1/2s$ and $Y=\cS^s_s(\rd)$.
   \end{theorem}\ \\ \ 
   \\ 
As a direct consequence, we deduce an analogous result for operators.
\begin{theorem}
     Let $1/2\leq s<r$. Consider the set $Y$ of all operators $T\in\cS^r_s(L^2)$ such that their Hermite expansion $T=\displaystyle\sum_{\gamma\in\bN^{2d}} a_{\gamma}L_{\Psi_\gamma}$ within $\cS^r_r(L^2)$ is convergent in the sense of the topology of $\cS^r_s(L^2)$. If for every $T\in Y$ there exist positive constants $C_f,\ c_f$ and $s_f$ $s.t.$ \begin{equation*}
      |a_{\gamma}|\leq C_f e^{-c_f|\gamma|^{s_f}},\quad \gamma\in\bN^{2d}.
      \end{equation*}
 Then the inequality holds for $s_f=1/2s$ and $Y=\cS^s_s(L^2)$.
\end{theorem}
\end{remark}

\section{Decay results for the Polarized Cohen's class and the Fourier-Wigner transform}
With the tools developed in Sections 3 and 4, we are now in a position to prove Theorem \ref{thmdecayQST}.

\subsection*{\textbf{Proof of Theorem \ref{thmdecayQST}}}
    Let $S,T\in\cS^{s}_{s;h}(L^2)$, by Theorem \ref{Weyldecayprop}, $\sigma_S,\sigma_T\in\displaystyle\bigcap_{\zeta<\overline{\zeta}}\cS^{s,\zeta}_s(\rdd)$, where $\overline{\zeta}=\overline{\zeta}(s,d,h)$ is defined by equation \eqref{zetasigned}. By equation \eqref{STFTforCohen},\begin{equation*}
       | Q_ST(w,z)|=|V_{\sigma_S}\sigma_T(U(w,z))|,\quad (w,z)\in\bR^{4d},
    \end{equation*}
    where $U(w,z)=(\frac{w_1+z_1}{2},\frac{w_2+z_2}{2},z_2-w_2,w_1-z_1)$. As a consequence, by applying Lemma \ref{stftdecay2} we get the estimate \begin{equation*}
        | Q_ST(w,z)|\lesssim e^{-\delta|U(w,z)|^{1/s}},\quad (w,z)\in\bR^{4d},
    \end{equation*}
    for every $\delta<\overline{\delta}$, with $\overline{\delta}$ given by,\begin{equation*}
         \overline{\delta}=\begin{cases}
                    \overline{\z}/4,\quad &s=1/2,\\
                    2^{1-3/2s}\overline{\z},\quad &1/2<s<1,\\
                    2^{-1/2s}\overline{\z},\quad & s\geq 1.
                     \end{cases}
    \end{equation*}
    
       We conclude by observing that $(|U(w,z)|)^{1/s}\geq (\frac{1}{\|U^{-1}\|_{op}}|(w,z)|)^{1/s}$ and \\  $(\|U^{-1}\|_{op})^{-1/s}=2^{-1/2s}$, hence, \begin{equation*}
           | Q_ST(w,z)|\lesssim e^{-\delta|U(w,z)|^{1/s}}\leq e^{-2^{-1/2s}\delta|(w,z)|^{1/s}},\quad (w,z)\in\bR^{4d},
       \end{equation*}
    for every $\delta<2^{-1/2s}\overline{\delta}$ with $\overline{\delta}$ as above.\ \\ 

Once the phase space decay of the Weyl symbol is known, it is also possible to compute the (double-)phase space decay of the Fourier-Wigner transform.

\begin{proposition}
    Let $s\geq 1/2,\ h>0$, $S\in\cS^s_{s;h}(L^2)$, then $\cF_W(S)$ satisfies:\begin{equation*}
        |\cF_W(S)(z)|\lesssim e^{-\zeta|z|^{1/s}},\quad |\widehat{\cF_W(S)}(\eta)|\lesssim e^{-\zeta|\eta|^{1/s}}, \quad z,\eta\in\rdd,
    \end{equation*}
    for every $\zeta<\overline{\zeta}=\overline{\zeta}(s,d,h)$, where $\overline{\zeta}$ is the one defined in \eqref{zetasigned}.
\end{proposition}

\begin{proof}
    We recall that \begin{equation*}
        \cF_W(S)(z)=\cF_{\Omega}\sigma_S(z),\quad \forall z\in\rdd.
    \end{equation*}
    Hence,\begin{align*}
        |\cF_W(S)(z)|=&|\cF_W(S)(z_1,z_2)|=|\cF_{\Omega}\sigma_S(z_1,z_2)|=|\widehat {\sigma_S}(z_2,-z_1)|,\ \forall z\in\rdd\\ \ \\ 
        |\widehat{\cF_W(S)}(\eta)|=&|\widehat{\cF_W(S)}(\eta_1,\eta_2)|=|\cF(\widehat{\sigma_S)}(\eta_2,-\eta_1)|=|\sigma_S(-\eta_2,\eta_1)|,\ \forall \eta\in\rdd.
    \end{align*}

    Moreover $|(z_1,z_2)|=|(z_2,-z_1)|,$ $\forall (z_1,z_2)\in\rdd$ and $|(-\eta_2,\eta_1)|=|(\eta_1,\eta_2)|$, $\forall (\eta_1,\eta_2)\in\rdd$, so $\cF_W(S)$ presents the same (double-)phase space decay of $\sigma_S$.
\end{proof}

\section*{Acknowledgements}
The second author has been supported by the Gruppo Nazionale per l’Analisi Matematica, la Probabilità e le loro Applicazioni (GNAMPA) of the Istituto Nazionale di Alta Matematica (INdAM).

\end{document}